\documentclass[12pt]{amsart}

\usepackage[left=15mm, right=15mm, top=15mm, bottom=15mm]{geometry}

\usepackage{float}
\usepackage[font=small,labelsep=period, figurename={Рис.}]{caption}

\usepackage[english]{babel}
\usepackage[T1]{fontenc}
\usepackage[utf8]{inputenc}

\theoremstyle{plain}
    \newtheorem{theorem}{Theorem}[section]
    \newtheorem{lemma}[theorem]{Lemma}
    
    \newtheorem{corollary}[theorem]{Corollary}

\theoremstyle{definition}
    \newtheorem{remark}[theorem]{Remark}

    \newtheorem{example}[theorem]{Example}

\usepackage[
    draft = false,
    unicode = true,
    colorlinks = true,
    allcolors = blue,
    hyperfootnotes = true,
    citecolor = red
]{hyperref}
\usepackage{amsfonts,amsmath,amssymb,amscd,amsthm,url}
\usepackage[inline]{enumitem}
\usepackage{graphicx,epsf,afterpage, wrapfig}
\usepackage{soul}
\usepackage{multicol}
\usepackage{array, tabularx}
\usepackage{braket}
\usepackage{epigraph}
\usepackage{rotating, floatflt}
\usepackage{xstring} 
\usepackage{etoolbox}

\usepackage[
backend=biber,
style=numeric-comp,
sorting=none,
giveninits=true
]{biblatex}
\usepackage{csquotes}

\usepackage{xcolor}

\usepackage{ulem}

\usepackage{tikz}
\usetikzlibrary{positioning, calc, intersections, through, arrows, matrix, chains, math}
\usetikzlibrary{arrows.meta}
\usetikzlibrary{shadows}
\usetikzlibrary{graphs}
\usetikzlibrary{graphs.standard}
\usetikzlibrary{patterns}
\usetikzlibrary{decorations.pathreplacing,calligraphy,backgrounds}

\DeclareFieldFormat{usera}{\href{https://arxiv.org/abs/#1}{\texttt{arXiv:#1}}}

\renewbibmacro*{finentry}{\printfield{usera}\newunit\finentry}

\renewbibmacro{in:}{%
  \iffieldundef{usera}
    {\printtext{\bibstring{in}\intitlepunct}}
    {}%
}

\makeatletter
\patchcmd{\@begintheorem}
    {\the\thm@headpunct}
    {\ifstrempty{#3}{\the\thm@headpunct}
        {{\normalfont\the\thm@headpunct}}}
    {}{}
\makeatother

\newcommand\norm[1]{\ensuremath{\left\lVert#1\right\rVert}}

\DeclareMathOperator{\bas}{bas}

\DeclareMathOperator{\diag}{diag}

\newcommand{\Ecal}{\mathcal{E}}

\newcommand{\Hcal}{\mathcal{H}}

\newcommand{\Scal}{\mathcal{S}}

\newcommand{\Ucal}{\mathcal{U}}

\newcommand{\Ycal}{\mathcal{Y}}

\newcommand{\defing}[1]{\textbf{\emph{\mathversion{bold}#1}}}

\newcommand{\R}{\ensuremath{\mathbb{R}}}
\newcommand{\Z}{\ensuremath{\mathbb{Z}}}

\newcommand{\seg}[1]{\ensuremath{[\,#1\,]}}

\renewcommand{\geq}{\geqslant}
\renewcommand{\le}{\leqslant}
\renewcommand{\leq}{\leqslant}

\newcounter{mcnt}

\newcounter{wordcnt}

\begin{document}

\title{Basic embeddings for continuous unitary-valued functions}

\author{Sviatoslav V. Dzhenzher}

\begin{abstract}
    Following Sternfeld, we call a compact subset of Euclidean space basic if every continuous real-valued function on it is a sum of continuous functions of the individual coordinates.
    We prove that the same class of sets arises if we replace sums by products and consider continuous unitary-valued maps sufficiently close to the identity.
    On basic sets, allowing repeated coordinates yields precisely the maps into a connected finite-dimensional Lie group that are homotopic to a constant.
    We also show that every continuous map from the boundary of the unit square into a special unitary group admits such a factorisation, although the boundary is not basic.
\end{abstract}

\thanks{\hspace{-4mm}
S.\,V. Dzhenzher: sdjenjer@yandex.ru. orcid: 0009-0008-3513-4312
\\
Moscow Institute of Physics and Technology 141701, Institutskii lane 9, Dolgoprudny, Russia}

\maketitle
\thispagestyle{empty}


\vspace{3mm}

\section{Introduction}

Why does an equation of degree seven appear in Hilbert's 13th problem?
In 1900, Hilbert began his discussion of this problem with a few words on nomography, the art of solving equations by means of drawings \cite[Problem~13]{Hilbert1902} \cite{Morris-2021-hilbert13}.
A nomogram for a function of two variables allows one to read off its value from the two given arguments.
Using the result of one such calculation as an argument in the next, one can evaluate superpositions of functions of two variables.

The general equations of degrees five and six could already be reduced to equations depending on at most two parameters.
For the equation of degree seven, the reduction studied by Hamilton in 1836 \cite{Hamilton1836} left three parameters.
Hilbert conjectured that one could not express a root in terms of these three parameters by finitely many superpositions of continuous functions of two variables.

More than half a century later, Kolmogorov and Arnold disproved the continuous version of Hilbert's conjecture.
In 1956, Kolmogorov proved that every continuous function of several variables on a cube is a superposition of continuous functions of three variables \cite{Kolmogorov56}.
In 1957, Arnold, then a student at Moscow State University, showed that every continuous function of three variables on a cube is a superposition of continuous functions of two variables \cite{Arnold57}.
Later that year, Kolmogorov showed that, if we allow continuous functions of one variable, the only function of two variables we need is addition \cite{Kolmogorov57}.
We state the Kolmogorov--Arnold representation theorem in a form allowing a separate outer function for each summand.

\begin{theorem}[Kolmogorov--Arnold]\label{t:ka}
    Let $d>1$ be an integer.
    For $1\leq q\leq 2d+1$ and $1\leq p\leq d$, one can choose continuous functions $\phi_{q,p}\colon\seg{0,1}\to\R$ with the following property:
    for every $f\in C(\seg{0,1}^d,\R)$ there exist $g_1,\ldots,g_{2d+1}\in C(\R,\R)$ such that
    \[
        f(x_1,\ldots,x_d)
        =\sum_{q=1}^{2d+1}g_q\left(\sum_{p=1}^d\phi_{q,p}(x_p)\right)
        \qquad\text{for all }(x_1,\ldots,x_d)\in\seg{0,1}^d.
    \]
\end{theorem}

Consider, for example, the unit square.
The five inner sums in Theorem~\ref{t:ka} are continuous functions of two variables which we can fix once and for all.
To represent an arbitrary continuous function on the square, we need only choose five functions of one variable.
Can we do the same with four inner functions if we allow them to be \emph{arbitrary} continuous functions of two variables?

This question admits a geometric reformulation.
Let us take the inner functions as the coordinates of a map of the square into a Euclidean space.
They must separate points, since otherwise no function represented in this way could distinguish two points with the same image.
Since the square is compact, we obtain an embedding.
Moreover, every continuous real-valued function on its image is a sum of continuous functions of the individual coordinates.
Such an embedding is called \emph{basic}.

In 1965, Ostrand extended the basic embedding theorem from cubes to arbitrary finite-dimensional compact metric spaces \cite{Ostrand65}.
The number of coordinates in his basic embedding is twice the dimension of the space plus one.
Twenty years later, Sternfeld proved that this estimate is sharp for every such space of dimension greater than one \cite{Sternfeld85,Sternfeld89}.
In particular, no four continuous functions on the square will do \cite[Theorem~5]{Sternfeld85}.
For the role of Sternfeld's arrays in the proof of this assertion, see \cite{Dzhenzher24}.

In 1987, Hecht-Nielsen interpreted the Kolmogorov--Arnold representation theorem as an existence theorem for a neural network with one hidden layer \cite{HechtNielsen87}.
The relevance of this observation to learning was soon debated.
In 1989, Girosi and Poggio published a paper entitled \emph{Representation Properties of Networks: Kolmogorov's Theorem Is Irrelevant} \cite{Girosi-Pogio}.
Two years later, K\r{u}rkov\'a replied with \emph{Kolmogorov's Theorem Is Relevant} \cite{Kurkova91}.
In 2024, Liu et al.\ introduced Kolmogorov--Arnold networks (KANs) \cite{KAN, KAN2}.
In these networks, each edge carries a function of one variable, typically a spline, which is learnt from data.

Several quantum analogues of KANs have since been proposed.
For example, Jiang et al.\ \cite{QKAN-variation} realise an activation function by feeding the same input several times into a single-qubit circuit.
Ivashkov et al.\ \cite{QKAN-Ivashkov-etal} use quantum singular value transformation to implement the activation functions.

One can also ask for quantum analogues of the representation theorem itself.
In \cite{Dzhenzher26-alg-QKA}, we represented expectation values on product states in terms of a fixed family of local observables.
In \cite{Dzhenzher26-qbka-appx}, we approximated continuous functions by measurement probabilities.
In the present paper, as in \cite{Dzhenzher26-unit-QKA}, we are interested in representing the unitary evolution itself.

Let us return to the unit square.
Suppose that the two coordinates of a point of the square are the input parameters of a quantum circuit.
We first evaluate a fixed family of continuous real-valued functions of these parameters.
Each gate is then allowed to depend continuously on just one of the resulting numbers.
Which families allow us to realise every continuous unitary-valued map on the square in this way?
Taking the fixed functions as coordinates, we arrive at the question of basicness with addition replaced by matrix multiplication.

The construction in \cite[Theorem~2.3]{Dzhenzher26-unit-QKA} uses the same inner functions several times.
For sums, we can always collect the terms depending on the same inner function.
For products, two such factors may be separated by a third one which does not commute with either of them.
Can we then make do with four fixed inner functions by using them sufficiently many times?

We show that four do not suffice even if we restrict ourselves to maps taking values in an arbitrarily small neighbourhood of the identity.
More generally, we characterise the compact sets on which every continuous unitary-valued map sufficiently close to the identity is a product of continuous unitary-valued functions of the individual coordinates.
As Corollary~\ref{cor:loc-ubas} states, these are precisely the basic sets, whether or not we allow repetitions.

What happens if we drop the restriction on the range of the map?
For a basic set and a connected finite-dimensional Lie group, we show that a continuous map admits a factorisation with repetitions if and only if it can be continuously deformed to a constant map.
Since the square is contractible, the five inner functions from Theorem~\ref{t:ka} suffice for \emph{all} continuous unitary-valued maps on the square.
Here we count the distinct inner functions.
The number of factors may depend on the map.

Finally, consider the boundary of the square with its two original coordinates.
Even its four vertices fail to form a basic set.
Nevertheless, Theorem~\ref{t:su} shows that every continuous map of the boundary into the special unitary group admits a factorisation in these two coordinates, provided that repetitions are allowed.
For the full unitary group, such a factorisation may fail even for maps arbitrarily close to the identity.

The article is organised as follows.
In Section~\ref{s:backgr} we introduce basicness for group-valued maps and state our local results.
In Section~\ref{s:global} we study global factorisations and consider the boundary of the square.
Section~\ref{s:proof} contains the proofs of Theorems~\ref{t:ubas-bas}, \ref{t:local-bas}, \ref{t:nil-hom} and~\ref{t:su}.
Section~\ref{s:conclusion} concludes the paper with the discussion of the results and outlines further research.

\section{Background, main notions and preliminary results}\label{s:backgr}

Let \(d>1\) be an integer.
A compact set $X \subset \R^d$ is said to be \defing{basic} if any \(f \in C(X,\R)\) admits a representation
\[
    f(x) = f_1(x_1)+\ldots + f_d(x_d)
    \quad\text{for}\quad f_1,\ldots,f_d \in C(\R,\R),\quad
    x = (x_1,\ldots,x_d)\in X.
\]
A \emph{basic embedding} is an embedding whose image is basic.
A simple example of a non-basic set is \(\{0,1\}^2\subset \R^2\).
Also, Kolmogorov--Arnold representation theorem (Theorem~\ref{t:ka}) provides the basic embedding \([\,0,1\,]^d \to \R^{2d+1}\) for $d>1$;
and the Sternfeld theorem on arrays provides that there are no basic embeddings \([\,0,1\,]^d \to \R^{2d}\) for $d>1$; for details, see \cite{Sternfeld85, Sternfeld89, Dzhenzher24}.

Let $G$ be a topological group and let $X\subset\R^d$ be a compact set.
We say that $X$ is \defing{$G$-basic} if any \(u\in C(X,G)\) admits a representation
\[
    u(x)=u_1(x_1)\cdots u_d(x_d)
    \quad\text{for}\quad u_1,\ldots,u_d\in C(\R,G),\quad
    x = (x_1,\ldots,x_d)\in X.
\]
This is a generalisation of basicness since
\[
    \text{$X$ is basic} \Longleftrightarrow
    \text{$X$ is $(\R,+)$-basic}.
\]
Denoting by
\[
    \bas(X,G):=
    \left\{
        u\in C(X,G) \;:\;
        u(x)=u_1(x_1)\cdots u_d(x_d),
        \quad u_1,\ldots,u_d\in C(\R,G)
    \right\}
\]
the set of maps $u$ admitting such representations, we can say that
\[
    \text{$X$ is $G$-basic}
    \Longleftrightarrow
    \text{$\bas(X,G)=C(X,G)$.}
\]

Recall that for \(A\subset G\), we denote by \(\braket{A}\subset G\) the subgroup generated by~$A$.
It is clear that if $G$ is abelian, then $\Braket{\bas(X,G)} = \bas(X,G)$.
However, in the non-abelian case we may have strict inclusions
\[
    \bas(X,G) \subset \Braket{\bas(X,G)} \subset C(X,G).
\]
So, \(u\in\Braket{\bas(X,G)}\) means that $u$ admits a representation
\[
    u(x)=u_1(x_{j_1})\cdots u_L(x_{j_L})
    \quad\text{for}\quad L\geq 1, \quad j_1,\ldots,j_L \in \{1,\ldots,d\}, \quad u_1,\ldots,u_L\in C(\R,G).
\]
We say that $X$ is \emph{$G$-basic} \defing{with repetitions} if $\Braket{\bas(X,G)}=C(X,G)$.
It is clear that
\[
    \text{$X$ is $G$-basic} \Longrightarrow
    \text{$X$ is $G$-basic with repetitions}.
\]

Finally, we say that $X$ is \defing{locally} \emph{$G$-basic} (\emph{with repetitions}) if for some open neighbourhood $O\subset G$ of the identity we have
\[
    C(X,O) \subset \bas(X,G)
\]
(or
\[
    C(X,O) \subset \Braket{\bas(X,G)},
\]
respectively).

The most interesting choices of $G$ are
\begin{itemize}
    \item $\Ucal(1)=(S^1,\cdot)$~--- which gives the multiplicative analogue of the classical basic sets,
    \item $\Ucal(N)$~--- for unitary-valued functions,
    \item $\Scal\Ucal(N)$~--- for the unexpected distinction from the previous case,
    \item $\Ucal(\Hcal)$~--- for the unitary representations in a Hilbert space.
\end{itemize}
For example, in \cite{Dzhenzher26-unit-QKA} it was shown that the Kolmogorov--Arnold representation theorem provides a locally $\Ucal(N)$-basic embedding with repetitions.
We will mostly focus on \(\Ucal(N)\), \(\Scal\Ucal(N)\), and generally Lie groups; see, if necessary, \cite{Lee2012Smooth, Knapp2002}.

The following two theorems establish an equivalence between classical basicness and local \(\Ucal(N)\)-basicness.
A related result is implicit in the proof of \cite[Theorem~2.3]{Dzhenzher26-unit-QKA}.

\begin{theorem}\label{t:ubas-bas}
    Let $N\geq 1$. For a compact set $X \subset \R^d$,
    \[
        \text{$X$ is locally $\Ucal(N)$-basic with repetitions} \Longrightarrow
        \text{$X$ is basic}.
    \]
\end{theorem}

\begin{theorem}\label{t:local-bas}
    Let $G$ be a finite-dimensional Lie group.
    For a compact set $X \subset \R^d$,
    \[
        \text{$X$ is basic} \Longrightarrow
        \text{$X$ is locally $G$-basic}.
    \]
\end{theorem}

\begin{corollary}\label{cor:loc-ubas}
    Let \(N\geq 1\).
    For a compact set $X \subset \R^d$,
    \[
        \text{$X$ is basic} \Longleftrightarrow
        \text{$X$ is locally $\Ucal(N)$-basic} \Longleftrightarrow
        \text{$X$ is locally $\Ucal(N)$-basic with repetitions}.
    \]
\end{corollary}

\begin{proof}
    Follows from the two theorems above, since $\Ucal(N)$ is a finite-dimensional Lie group.
\end{proof}

Hence, all of Sternfeld's results on basic sets and arrays are applicable to local $\Ucal(N)$-basicness.

\section{Global $G$-basicness}\label{s:global}

Here we will focus on the (globally) $G$-basic sets.
As in the previous section, recall that $d>1$ and \(X\subset \R^d\) is a compact set.

\begin{remark}[standard notions from topology; see {\cite[Sections~23--25]{Munkres2000}} and {\cite[Section~1.1]{Hatcher2001AT}}]
    \leavevmode
    \begin{itemize}[topsep=0pt]
        \item A space $Y$ is \emph{connected} if it cannot be written as the union of two disjoint nonempty open sets.
    
        \item A space $Y$ is \emph{path-connected} if any two points of $Y$ can be joined by a path, i.e., a continuous map $\gamma\colon\seg{0,1}\to Y$ with the prescribed endpoints.
    
        \item A space $Y$ is \emph{locally path-connected} if every neighbourhood of each point $y\in Y$ contains a path-connected open neighbourhood of $y$.
    
        \item A \emph{loop} based at $y_0\in Y$ is a path $\gamma$ with $\gamma(0)=\gamma(1)=y_0$.
        The \emph{fundamental group} $\pi_1(Y,y_0)$ consists of the homotopy classes of such loops, with multiplication given by concatenation.
        Here two loops are homotopic if one can be continuously deformed into the other while keeping both endpoints fixed at $y_0$.
    
        \item A space $Y$ is \emph{simply connected} (or \emph{$1$-connected}) if it is path-connected and $\pi_1(Y,y_0)$ is trivial for some, equivalently every, $y_0\in Y$.
        Thus every loop can be contracted to the constant loop at its basepoint with both endpoints fixed throughout.
    
        \item A space $Y$ is \emph{contractible} if the identity map of $Y$ is homotopic to a constant map.
    \end{itemize}
    
    We have the implications
    \[
        \text{contractible}\Longrightarrow
        \text{simply connected}\Longrightarrow
        \text{path-connected}\Longrightarrow
        \text{connected}.
    \]
\end{remark}

For a compact set $X\subset\R^d$ and a finite-dimensional Lie group $G$,
we equip $C(X,G)$ with the topology of uniform convergence.

\begin{remark}[standard facts from topology]
    \leavevmode
    \begin{itemize}[topsep=0pt]
        \item The topology of uniform convergence coincides with the compact-open topology \cite[Proposition~A.13]{Hatcher2001AT}, i.e. the topology generated by the subbasis consisting of the sets
        \[
            \{u\in C(X,G):u(K)\subset O\},
        \]
        where $K\subset X$ is compact and $O\subset G$ is open.
        In particular, $C(X,O)$ is open in $C(X,G)$ for any open $O\subset G$.
    
        \item The connected component of a point is the largest connected subset containing it.
    
        \item Two maps in $C(X,G)$ belong to the same path component if and only if they are homotopic \cite[Proposition~A.14]{Hatcher2001AT}.
    
        \item The space $C(X,G)$ is locally path-connected, as follows by contracting sufficiently small neighbourhoods of the identity in local coordinates and applying translations.
        Hence, its connected components coincide with its path components \cite[Theorem~25.5]{Munkres2000}.
    
        \item In particular, every connected Lie group is path-connected since it is locally homeomorphic to a Euclidean space.
    
        \item For a Lie group $G$ with the identity $e$, we write $\pi_1(G):=\pi_1(G,e)$.
    
        \item Consequently, the connected component $C(X,G)_0$ of the identity consists precisely of the maps homotopic to the constant map $x\mapsto e$.
    \end{itemize}
\end{remark}

\begin{theorem}\label{t:nil-hom}
    Let \(G\) be a connected finite-dimensional Lie group, and let \(X\subset\R^d\) be a basic set.
    Then
    \[
        \Braket{\bas(X,G)} = C(X,G)_0,
    \]
    where $0$ denotes the connected component of the identity.
\end{theorem}

\begin{corollary}\label{cor:conn-gbas}
    Let $G$ be a connected finite-dimensional Lie group. For a basic set $X\subset\R^d$,
    \[
        \text{$X$ is $G$-basic with repetitions}
        \Longleftrightarrow
        \text{$C(X,G)$ is connected}
        \Longleftarrow
        \text{$X$ is contractible.}
    \]
\end{corollary}

\begin{proof}
    Indeed, the equivalence follows immediately from Theorem~\ref{t:nil-hom}.
    If $X$ is contractible, composing $u\in C(X,G)$ with a contraction of $X$ gives a path from $u$ to a constant map in $C(X,G)$.
    Since a connected Lie group is path connected, every constant map can in turn be joined to the identity.
    Here and below, a continuous homotopy on $X\times\seg{0,1}$ gives a continuous path in $C(X,G)$ by uniform continuity.
\end{proof}

\begin{example}
    The cross
    \[
        X = \seg{-1,1} \times 0 \cup 0 \times \seg{-1,1}
    \]
    is basic and contractible.
    Hence $X$ is $G$-basic with repetitions for any connected finite-dimensional Lie group, by Corollary~\ref{cor:conn-gbas}.
\end{example}

\begin{example}
    The image of any basic embedding of $\seg{0,1}^d$ into $\R^{2d+1}$ is contractible.
    Hence this image is $G$-basic with repetitions for every connected finite-dimensional Lie group $G$, by Corollary~\ref{cor:conn-gbas}.
    Thus, the same inner functions as in the classical Kolmogorov--Arnold theorem suffice for arbitrary continuous $G$-valued maps if repetitions are allowed.
    The number of factors may depend on the target map.
\end{example}

\begin{corollary}\label{cor:ubas-conn}
    Let $N\geq 1$. For a compact set $X\subset\R^d$,
    \[
        \text{$X$ is $\Ucal(N)$-basic with repetitions}
        \Longleftrightarrow
        \text{$X$ is basic and $C(X,\Ucal(N))$ is connected.}
    \]
\end{corollary}

\begin{proof}
    Global $\Ucal(N)$-basicness with repetitions implies its local counterpart, so Theorem~\ref{t:ubas-bas} provides basicness.
    The rest follows from Theorem~\ref{t:nil-hom}.
\end{proof}

\begin{example}
    Fix $N\geq 1$.
    To see why connectedness matters, let $h$ be a basic embedding of the closed unit disc into $\R^5$ and put $X=h(S^1)$.
    Such an embedding exists since the disc is homeomorphic to the square.
    The set $X$ is basic since any \(f\in C(X,\R)\) extends over the embedded disc by setting $F(h(rz))=rf(h(z))$ for $z\in S^1$ and $0\le r\le 1$.
    On the other hand, since $X$ is homeomorphic to $S^1$ and
    \[
        \pi_1(\Ucal(N))\cong\Z,
        \qquad
        \pi_1(\Scal\Ucal(N))=0,
    \]
    the space $C(X,\Ucal(N))$ is disconnected, whereas $C(X,\Scal\Ucal(N))$ is path-connected.
    (Here we have used that for a connected Lie group $G$, the connected components of $C(S^1,G)$ correspond bijectively to the elements of $\pi_1(G)$.)
    Hence, by Corollaries~\ref{cor:conn-gbas} and~\ref{cor:ubas-conn}, $X$ is $\Scal\Ucal(N)$-basic with repetitions but is not $\Ucal(N)$-basic with repetitions.
\end{example}

Finally, we present results demonstrating the non-equivalence of basicness and $G$-basicness with repetitions in certain specific cases.
It is well known that the boundary of the unit square is not basic.
Hence, the following theorem implies that the equivalence of basicness and local $G$-basicness with repetitions fails for \(G=\Scal\Ucal(N)\).

\begin{theorem}\label{t:su}
    For every \(N\geq 2\), the boundary \(\partial[\,0,1\,]^2\subset \R^2\) of the unit square is \(\Scal\Ucal(N)\)-basic with repetitions.
\end{theorem}

\begin{remark}
    The qualification \emph{with repetitions} is essential here.
    If $u(x,y)=u_1(x)u_2(y)$ on the four corners, then
    \[
        u(0,0)^{-1}u(0,1)=u(1,0)^{-1}u(1,1).
    \]
    For arbitrarily small $s>0$ the map
    \[
        u(x,y)=\diag(e^{isxy},e^{-isxy},1,\ldots,1)
    \]
    violates this identity and converges uniformly to $I$ as $s\to0$.
    Thus the boundary of the square is not even locally $\Scal\Ucal(N)$-basic without repetitions.
\end{remark}

\section{Proofs}\label{s:proof}

\begin{proof}[Proof of Theorem~\ref{t:ubas-bas}]
    For simplicity, one may first read the proof for $X$ being connected.

    Let \(O\) be an open neighbourhood of the identity provided by local \(\Ucal(N)\)-basicness with repetitions.
    Fix any continuous function \(f\colon X\to \R\).
    For \(\lambda>0\), denote
    \[
        u_\lambda(x) := \diag(e^{i\lambda f(x)}, \underbrace{1,\ldots,1}_{N-1}).
    \]

    Since $\norm{u_\lambda(x)-I}_{\rm op}\leq\lambda\norm{f}_\infty$, there exists $\delta>0$ such that $u_\lambda(X)\subset O$ whenever $0<\lambda<\delta$.
    For each such $\lambda$ we can therefore write
    \[
        u_\lambda(x)=\prod_{k=1}^{L_\lambda} u_{\lambda,k}(x_{j_{\lambda,k}}),
        \qquad u_{\lambda,k}\in C(\R,\Ucal(N)).
    \]
    Here both the number and the order of the factors may depend on $\lambda$.

    Each determinant is a continuous map from $\R$ to the unit circle.
    It has a continuous argument $a_{\lambda,k}\colon\R\to\R$, so that $\det u_{\lambda,k}(t)=e^{ia_{\lambda,k}(t)}$.
    Indeed, apply the lifting criterion \cite[Proposition~1.33]{Hatcher2001AT} to the covering $s\mapsto e^{is}$, using that $\R$ is simply connected and locally path connected.

    Taking determinants allows us to collect all terms depending on the
    same coordinate. Set
    \[
        f_{\lambda,p}=\sum_{k:\,j_{\lambda,k}=p}a_{\lambda,k}\qquad p=1,\ldots,d,
    \]
    with empty sums equal to zero. Then
    \[
        h_\lambda(x)=\frac{1}{2\pi}\left(\lambda f(x)-\sum_{p=1}^d f_{\lambda,p}(x_p)\right) \in\Z.
    \]
    Since the space \(C(X,\R)\) is separable, and since for distinct functions \(h_\lambda, h\mu\in C(X,\Z)\) we have \(\norm{h_\lambda - h_\mu} \geq 1\), we obtain that there are at most countably many distinct functions $h_\lambda$.
    Since $(0,\delta)$ is uncountable, there exist distinct $\lambda,\mu$ in this interval with $h_\lambda=h_\mu$.
    Subtraction gives
    \[
         f(x)=\sum_{p=1}^d \frac{f_{\lambda,p}(x_p)-f_{\mu,p}(x_p)}{\lambda-\mu},
    \]
    as required.
\end{proof}

To prove Theorem~\ref{t:local-bas}, we use the following version of the Lyusternik--Graves theorem (for details, see \cite[p.~504]{Ioffe}).
Roughly speaking, it states that the surjectivity of the differential of a sufficiently regular map implies the local surjectivity of the map itself.

Denote by \(B(0,r)\) the open ball around the origin of the radius~$r$ in a Banach space.

\begin{theorem}[Lyusternik--Graves]\label{t:Lyusternik-Graves}
    Let $\Ecal$ and $\Ycal$ be Banach spaces, and let $F$ be a map from an open neighbourhood of $0$ in $\Ecal$ to $\Ycal$.
    Suppose that $F$ is strictly differentiable at $0$, i.e., there exists a bounded linear operator $T\colon \Ecal\to \Ycal$ such that
    \[
        \lim_{\substack{A,B\to 0\\ A\neq B}}
        \frac{\norm{F(A)-F(B)-T(A-B)}}{\norm{A-B}}=0.
    \]
    If $T$ is surjective, then there exists $c>0$ such that
    \[
        B(F(0),t)\subset F(B(0,ct))
    \]
    for all sufficiently small $t>0$.
    In particular, if $F(0)=0$, then the image of $F$ contains a neighbourhood of zero.
\end{theorem}

The key observation is that the addition operation in the definition of basicness can be locally replaced by a nonlinear operation whose first-order approximation at zero is addition.
The following lemma makes this observation precise.

\begin{lemma}[Non-linear superposition]\label{l:nonlinear}
    Let $X\subset\R^d$ be a basic set, and let $J\subset\R$ be a compact interval such that $X\subset J^d$.
    Let $Z\subset(\R^m)^d$ be an open neighbourhood of zero, and let $q\colon Z\to\R^m$ be a continuously differentiable map such that
    \[
        q(0)=0,
        \qquad
        Dq(0)(z_1,\ldots,z_d)=\sum_{p=1}^d z_p.
    \]
    Then, for any neighbourhood $W\subset\R^m$ of zero, there exists $\varepsilon>0$ such that any $f\in C(X,\R^m)$ with $\norm{f}_\infty<\varepsilon$ admits a representation
    \[
        f(x)=q(f_1(x_1),\ldots,f_d(x_d)),
        \qquad x=(x_1,\ldots,x_d)\in X,
    \]
    where $f_1,\ldots,f_d\in C(J,W)$ and
    $(f_1(x_1),\ldots,f_d(x_d))\in Z$ for all $x\in X$.
\end{lemma}

\begin{proof}
    Consider the Banach spaces
    \[
        \Ecal:=C(J,\R^m)^d,
        \qquad
        \Ycal:=C(X,\R^m),
    \]
    equipped with the norms
    \[
        \norm{A}_\Ecal:=\max_{1\le p\le d}\norm{A_p}_\infty,
        \qquad
        \norm{y}_\Ycal:=\norm{y}_\infty.
    \]
    Define the map $F\colon B_\Ecal(0,r)\to \Ycal$ from a sufficiently small neighbourhood \(B_\Ecal(0,r) \subset \Ecal\) of zero,
    \[
        B_{\R^m}(0,r) \subset W, \quad B_{\R^m}(0,r)^d\subset Z,
    \]
    by
    \[
        F(A)(x):=q(A_1(x_1),\ldots,A_d(x_d)).
    \]
    We claim that $F$ is strictly differentiable at zero with the differential
    \[
        T(A)(x):=\sum_{p=1}^d A_p(x_p).
    \]
    Since $X$ is basic, applying the definition of basicness to each of the $m$ components of an arbitrary function from $\Ycal$, we obtain that $T$ is surjective.
    Moreover, $F(0)=0$.
    Hence, by Theorem~\ref{t:Lyusternik-Graves} (Lyusternik--Graves), the image of $F$ contains a neighbourhood of zero, which is exactly the statement of the lemma.

    It remains to prove the claim.
    Equip $(\R^m)^d$ with the norm
    \[
        \norm{z}_*:=\max_{1\le p\le d}\norm{z_p}.
    \]
    Since $q$ is continuously differentiable, by the mean value inequality \cite[Theorem~9.19]{Rudin-1976-pma}, for any $\varepsilon>0$ there exists $0<\delta<r$ such that
    \[
        \norm{q(z)-q(w)-Dq(0)(z-w)}
        \le \varepsilon\norm{z-w}_*
    \]
    whenever $\norm{z}_*,\norm{w}_*<\delta$.
    Applying this inequality pointwise and taking the supremum over $x\in X$, we obtain
    \[
        \norm{F(A)-F(B)-T(A-B)}_\Ycal
        \le \varepsilon\norm{A-B}_\Ecal
    \]
    whenever $\norm{A}_\Ecal,\norm{B}_\Ecal<\delta$.
    This proves the claim.
\end{proof}

\begin{proof}[Proof of Theorem~\ref{t:local-bas}]
    The idea is to express the group multiplication in local coordinates and apply Lemma~\ref{l:nonlinear}.
    The only property of Lie groups that we need is the smoothness of the group multiplication in these coordinates.

    Let $m=\dim G$.
    If $m=0$, it suffices to take $O=\{e\}$.
    Otherwise, consider a coordinate chart $\varphi\colon V\to W$ around the identity $e\in G$, where $V\subset G$ and $W\subset\R^m$ are open neighbourhoods of $e$ and $0$, respectively, and $\varphi(e)=0$.
    Denote $\psi:=\varphi^{-1}$.

    In these coordinates, the multiplication of $d$ elements of $G$ is given by the map
    \[
        q(z_1,\ldots,z_d):=
        \varphi\left(\psi(z_1)\cdots\psi(z_d)\right).
    \]
    By continuity, $q$ is well-defined in some open neighbourhood $Z\subset W^d$ of zero.
    Moreover, $q$ is smooth by the definition of a Lie group (see, e.g., \cite[Chapter~7]{Lee2012Smooth}).

    Since $\psi(0)=e$, we have $q(0)=0$ and
    \[
        q(0,\ldots,0,z_p,0,\ldots,0)=z_p.
    \]
    Hence, all the partial differentials of $q$ at zero are identity operators.
    By the linearity of the differential, we obtain
    \[
        Dq(0)(z_1,\ldots,z_d)=\sum_{p=1}^d z_p.
    \]

    Fix a compact interval $J\subset\R$ such that $X\subset J^d$.
    Let $\varepsilon>0$ be given by Lemma~\ref{l:nonlinear} for the map $q$ and the neighbourhood $W$.
    Set
    \[
        O:=\{u\in V:\norm{\varphi(u)}<\varepsilon\}.
    \]
    Clearly, $O$ is an open neighbourhood of the identity in $G$.

    Fix any $u\in C(X,O)$.
    Since $X$ is compact, the function $f:=\varphi\circ u$ satisfies $\norm{f}_\infty<\varepsilon$.
    Hence, by Lemma~\ref{l:nonlinear}, there exist $f_1,\ldots,f_d\in C(J,W)$ such that
    \[
        \varphi(u(x))
        =q(f_1(x_1),\ldots,f_d(x_d))
        =\varphi\left(\psi(f_1(x_1))\cdots\psi(f_d(x_d))\right).
    \]
    By the injectivity of $\varphi$, we obtain
    \[
        u(x)=\psi(f_1(x_1))\cdots\psi(f_d(x_d)).
    \]
    It remains to extend each function $u_p:=\psi\circ f_p$ continuously from $J$ to $\R$ by its endpoint values on the corresponding complementary rays.
\end{proof}

\begin{proof}[Proof of Theorem~\ref{t:nil-hom}]
    We need to show that
    \[
        C(X,G)_0 = \Braket{\bas(X,G)}.
    \]
    Let us show two inclusions.
    
    By Theorem~\ref{t:local-bas}, there exists an open neighbourhood $O$ of $e$ in $G$ such that
    \[
        C(X,O)\subset \bas(X,G)\subset \Braket{\bas(X,G)}.
    \]
    The set $C(X,O)$ is open in the compact-open topology and contains the identity.
    Every $u\in \Braket{\bas(X,G)}$ therefore has an open neighbourhood $u C(X,O)$ contained in $\Braket{\bas(X,G)}$.
    Thus $\Braket{\bas(X,G)}$ is open.
    Its complement is a union of open cosets, so $\Braket{\bas(X,G)}$ is closed as well.
    Since $\Braket{\bas(X,G)}$ contains the identity, connectedness gives $C(X,G)_0\subset \Braket{\bas(X,G)}$.

    Conversely, take $u\in \Braket{\bas(X,G)}$ and write $u(x)=\prod_{k=1}^L u_k(x_{j_k})$.
    The homotopy
    \[
        (x,t)\longmapsto\prod_{k=1}^L u_k(tx_{j_k}),\qquad 0\le t\le 1,
    \]
    joins $u$ to the constant map with value $\prod_{k=1}^L u_k(0)$.
    The arguments of the factors are allowed to leave the coordinate projections of $X$ since each $u_k$ is defined on $\R$.
    Every connected Lie group is path connected because it is locally path connected.
    Hence this constant map can be joined to the identity through constant maps.
    This proves $\Braket{\bas(X,G)}\subset C(X,G)_0$.
\end{proof}

Now we turn to the proof of Theorem~\ref{t:su}.
This is where repetitions come into play.
They allow us to use the commutator
\[
    [B(x),D(y)]=B(x)D(y)B(x)^{-1}D(y)^{-1}.
\]
If $D$ is a path from $I$ to $C$, the commutator equals $I$ along the bottom side of the square \(\seg{0,1}^2\), and $[B(x),C]$ along the top.
The following result \cite[Definition~1 and Example~2 in the arXiv version]{HallerTeichmann2003} gives precisely the desired representation near $I$.

\begin{theorem}[Haller--Teichmann]\label{t:haller-teichmann}
    Let $G$ be a compact semisimple Lie group.
    There exist an open neighbourhood $V\subset G$ of the identity~$e$, two fixed elements $C_1,C_2\in G$ and smooth maps $B_1,B_2\colon V\to G$ such that
    \[
        A=[B_1(A),C_1][B_2(A),C_2]\quad\text{for}\quad A\in V,
        \qquad B_1(e)=B_2(e)=e.
    \]
\end{theorem}

The following lemma can be viewed as a factorisation version of the null-homotopy property.
Indeed, without the factorisation requirement, its first assertion follows from the path-connectedness of $\Scal\Ucal(N)$, while the second one follows from its simple connectedness.
The essential point is that the homotopy itself admits a factorisation with repetitions.

\begin{lemma}[Factorisable null-homotopy]\label{l:comm-path}
    Let $a\colon \seg{0,1}\to \Scal\Ucal(N)$ be continuous for $N\geq 2$.
    There exists a continuous map $w\colon \seg{0,1}^2\to \Scal\Ucal(N)$ admitting a factorisation with repetitions such that
    \[
        w(x,0)=I,\qquad w(x,1)=a(x).
    \]
    If $a(0)=a(1)=I$, we may also require $w(0,y)=w(1,y)=I$ for all $y\in \seg{0,1}$.
\end{lemma}

\begin{proof}
    Since \(\Scal\Ucal(N)\) is compact and semisimple (see \cite[p.~113]{Knapp2002}), we can apply Theorem~\ref{t:haller-teichmann} in order to obtain $V\subset\Scal\Ucal(N)$, \(C_1,C_2\in\Scal\Ucal(N)\) and \(B_1,B_2\colon V\to\Scal\Ucal(N)\).
    Since \(\Scal\Ucal(N)\) is path-connected \cite[Proposition~1.136]{Knapp2002}, choose paths $D_1,D_2$ from $I$ to $C_1,C_2$, respectively.
    If $a(\seg{0,1})\subset V$, the observation preceding the lemma gives the required map
    \[
        w(x,y)=[B_1(a(x)),D_1(y)]\,[B_2(a(x)),D_2(y)].
    \]
    Indeed, setting $y=0$ makes both commutators trivial, while setting $y=1$ recovers the formula for $a(x)$.
    At either endpoint where $a(x)=I$, both commutators are trivial for every $y$.
    Each one-variable factor extends to $\R$ by its endpoint values.

    Now we move to an arbitrary $a$.
    We use the same open subgroup argument as in the proof of Theorem~\ref{t:nil-hom}.
    The paths $a$ for which the first assertion holds form a subgroup $H \subset C(\seg{0,1},\Scal\Ucal(N))$.
    Indeed, multiplying two solutions multiplies their top sides in the same order and leaves the bottom side equal to $I$.
    Taking inverses works as well, since we may reverse the order of the factors and invert each of them.
    By the previous paragraph, $H$ contains the neighbourhood $C(\seg{0,1},V)$ of the identity.
    Hence, for any \(a\in H\), the open neighbourhood \(aC(\seg{0,1},V)\) is contained in $H$.
    Thus, $H$ is open.
    It is also closed, since its complement is a union of open cosets.
    Also, $C(\seg{0,1}, \Scal\Ucal(N))$ is path-connected since $\seg{0,1}$ is contractible and $\Scal\Ucal(N)$ is path-connected.
    Hence, \(H=C(\seg{0,1}, \Scal\Ucal(N))\), which proves the first assertion.

    For the second assertion, use the same argument in the group of loops based at $I$, requiring the solutions to equal $I$ on the other three sides.
    The local construction still works, and this time the group is path-connected because $\Scal\Ucal(N)$ is simply connected \cite[Proposition~1.136]{Knapp2002}.
    Indeed, a contraction of a loop with both endpoints fixed is precisely a path in this group to the constant loop.
    Hence, the subgroup of loops admitting such a factorisation coincides with the whole group of loops based at $I$.
\end{proof}

\begin{proof}[Proof of Theorem~\ref{t:su}]
    Let $u\in C(\partial \seg{0,1}^2, \Scal\Ucal(N))$.
    The idea of the proof is to construct a factorisation of $u$ successively on the four sides of the square, as illustrated in Figure~\ref{fig:hom}.
    The key observation is that once we obtain the desired values on two opposite sides, the values at all four corners are already correct.
    Hence, the remaining two sides can be treated independently by the second part of Lemma~\ref{l:comm-path}.

    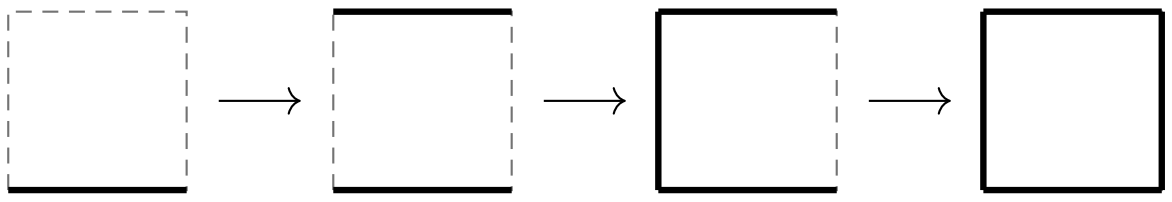
\begin{figure}[htbp]
        \centering
        \begin{tikzpicture}[x=1.18cm,y=1.18cm]
            \foreach \k in {0,1,2,3}{
                \begin{scope}[xshift=\k*2.15cm]
                    \draw[densely dashed,thin,black!55] (0,0) rectangle (1,1);
                    \draw[very thick] (0,0)--(1,0);
                    \ifnum\k>0 \draw[very thick] (0,1)--(1,1);\fi
                    \ifnum\k>1 \draw[very thick] (0,0)--(0,1);\fi
                    \ifnum\k>2 \draw[very thick] (1,0)--(1,1);\fi
                    \ifnum\k<3 \draw[->] (1.18,.5)--(1.64,.5);\fi
                \end{scope}
            }
        \end{tikzpicture}
        \caption{Successive construction of the factorisation.
        Solid sides indicate agreement with $u$}
        \label{fig:hom}
    \end{figure}

    \emph{Horizontal sides.}
    Start with the function $(x,y)\mapsto u(x,0)$.
    Obviously, it coincides with $u$ on the bottom side and admits a factorisation consisting of a single factor.
    To obtain the desired values on the top side, we need to multiply this function on the right by a function which equals $I$ on the bottom side and
    \[
        a(x):=u(x,0)^{-1}u(x,1)
    \]
    on the top side.
    By the first part of Lemma~\ref{l:comm-path}, there exists such a function $w$ admitting a factorisation with repetitions.
    Hence, the function
    \[
        v(x,y):=u(x,0)w(x,y)
    \]
    admits a factorisation with repetitions and coincides with $u$ on both horizontal sides.

    \emph{Vertical sides.}
    Consider the left side of the square.
    As above, we need to multiply $v$ on the right by a function which equals
    \[
        v(0,y)^{-1}u(0,y)
    \]
    on the left side and $I$ on the other three sides.
    Since $v$ already coincides with $u$ at all four corners, the above expression equals $I$ at $y=0$ and $y=1$.
    Thus, we can apply the second part of Lemma~\ref{l:comm-path}.
    Here we should use that, if $w$ is the function provided by the lemma, then
    \[
        (x,y)\mapsto w(y,1-x)
    \]
    has precisely the desired boundary values.
    Clearly, this change of variables preserves factorisation with repetitions.

    Similarly, we obtain the desired values on the right side without changing the values on the other three sides, this time using the change of variables $(x,y)\mapsto(y,x)$.

    The resulting product admits a factorisation with repetitions and coincides with $u$ on the entire boundary of the square.
\end{proof}

\section{Conclusions and further questions}\label{s:conclusion}

We have shown that classical basicness is equivalent to local $\Ucal(N)$-basicness, whether or not repetitions are allowed.
For a basic set $X$ and a connected finite-dimensional Lie group $G$, a continuous map $X\to G$ admits a factorisation with repetitions if and only if it is homotopic to a constant map.

What happens if $X$ is not basic?
Consider again the boundary of the unit square.
By Theorem~\ref{t:su}, it is $\Scal\Ucal(N)$-basic with repetitions for every $N\geq 2$.
Once the values at the four vertices are fixed, the commutators used in the proof allow us to correct the map on each side independently.
If we forbid repetitions, even local $\Scal\Ucal(N)$-basicness fails.
The same happens if we allow repetitions but replace $\Scal\Ucal(N)$ by $\Ucal(N)$.

This example suggests two questions.
For which connected Lie groups $G$ does local $G$-basicness with repetitions imply classical basicness for every compact set $X\subset\R^d$?
If we fix the group, say $G=\Scal\Ucal(2)$, which compact sets $X\subset\R^d$ are $G$-basic with repetitions?
Already in the plane, it would be interesting to find a geometric criterion analogous to Sternfeld's criterion for basicness in terms of arrays \cite{Sternfeld89,Skopenkov2010Basic}.

Allowing the embedding to vary, we can ask how the choice of the group affects the least number of coordinates needed.
Consider, for instance, the circle.
Ostrand's theorem \cite{Ostrand65} gives a basic embedding of the circle into $\R^3$.
By Skopenkov's characterisation of graphs admitting a basic embedding into the plane \cite[Theorem~2]{Skopenkov2010Basic}, three coordinates are necessary.
By Theorem~\ref{t:su}, two coordinates suffice for an $\Scal\Ucal(N)$-basic embedding with repetitions whenever $N\geq 2$.
For $\Ucal(N)$, no such embedding exists in any dimension, since $C(S^1,\Ucal(N))$ is disconnected (Corollary~\ref{cor:ubas-conn}).

More generally, let $X$ be a compact metric space of finite dimension $n\geq 1$ and let $G$ be a connected finite-dimensional Lie group.
What is the least $d$ for which $X$ admits an embedding into $\R^d$ whose image is $G$-basic with repetitions?
For such an embedding, every continuous map $X\to G$ extends to $\R^d$, since each factor is defined on the whole real line.
Hence every such map must be homotopic to a constant map.
Under this condition, Ostrand's theorem and Theorem~\ref{t:nil-hom} show that $2n+1$ coordinates suffice.
For $G=\Ucal(N)$ and $n>1$, this bound is sharp by Theorem~\ref{t:ubas-bas} and Sternfeld's dimension theorem \cite{Sternfeld85}.

Can the number of coordinates be decreased for the special unitary group?
In particular, does the \emph{whole} unit square admit an embedding into $\R^4$ whose image is $\Scal\Ucal(2)$-basic with repetitions?

\printbibliography

\end{document}